\documentclass[11pt,reqno,a4paper]{amsart}
\usepackage{amssymb}
\usepackage[margin=23mm,top=22mm,bottom=22mm]{geometry}
\usepackage[T1]{fontenc}
\usepackage{lmodern}
\usepackage[hidelinks]{hyperref}
\hypersetup{pdftitle={Counterexamples to the Stanley-Hibi conjecture on the unimodality of h-vectors},pdfauthor={Takayuki Hibi and Sora Miyashita}}
\newtheorem{theorem}{Theorem}[section]
\newtheorem*{conjecture}{Conjecture}
\theoremstyle{remark}
\newtheorem*{remark}{Remark}
\newcommand{\QQ}{\mathbb Q}
\newcommand{\Mtwo}{\texttt{Macaulay2}}
\newenvironment{macaulay}
  {\par\normalsize\linespread{1}\selectfont
   \begin{list}{}{\setlength{\leftmargin}{1.5em}\setlength{\topsep}{5pt}%
   \setlength{\partopsep}{0pt}\setlength{\parsep}{0pt}}\item\relax}
  {\end{list}}

\title[Counterexamples to the unimodality conjecture]{
Counterexamples to the Unimodality Conjecture for \(h\)-Vectors of Standard Graded Gorenstein Domains}
\author[T.~Hibi]{Takayuki Hibi}
\author[S.~Miyashita]{Sora Miyashita}
\address{Department of Pure and Applied Mathematics, Graduate School of Information Science and \mbox{Technology}, The University of Osaka, Suita, Osaka 565-0871, Japan}
\email[Takayuki Hibi]{hibi@math.sci.osaka-u.ac.jp}
\email[Sora Miyashita]{u804642k@ecs.osaka-u.ac.jp}
\date{}

\begin{document}
\begin{abstract}
\hyphenpenalty=10000 \emergencystretch=1em
The present paper disproves the unimodality conjecture for \(h\)-vectors of standard graded Gorenstein domains by constructing two standard graded Gorenstein domains of dimension two over $\QQ$ with nonunimodal $h$-vectors. The first is normal and has an isolated singularity. The second is the homogeneous coordinate ring of a projective monomial curve.
\end{abstract}
\maketitle

\section*{Introduction}
Stanley's seminal work \cite{S75} laid the foundations for the rich interplay between Combinatorics and Commutative Algebra.  One of the enduring challenges that have emerged from this interplay is the unimodality conjecture for $h$-vectors of standard graded Gorenstein domains.
 
Let $R$ be a semistandard graded algebra \cite[p.~307]{S91} of dimension $d$ over a field $K$ with Hilbert series
\[
 F(R,t)=\sum_{n\ge0}(\dim_K R_n)t^n=\frac{h_0+h_1t+\cdots+h_st^s}{(1-t)^d},\qquad h_0=1,\quad h_s\ne0.
\]
We call $h(R)=(h_0,h_1,\ldots,h_s)$ the $h$-vector of $R$. It is \emph{unimodal} if $$h_0\le\cdots\le h_j\ge\cdots\ge h_s$$ for some $0\le j\le s$.

Stanley \cite[Theorems~4.1 and~4.4]{S78} proved that a Cohen--Macaulay domain is Gorenstein if and only if its $h$-vector is symmetric.  Furthermore, in \cite[Example~4.3]{S78} (and \cite[p.~67]{S96}), Stanley constructed an Artinian standard graded Gorenstein algebra with $h$-vector $(1,13,12,13,1)$. \emph{Can the $h$-vector of a Gorenstein standard graded \mbox{domain} fail to be unimodal?}


The following conjecture goes back to \cite{H89} and Stanley \cite{S89}.

\begin{conjecture}[{\cite[Conjecture~1.5]{H89}, \cite[Conjecture~4~(a), p.~512]{S89}}]\label{conj:classical}
The $h$-vector of a standard graded Gorenstein domain is unimodal.
\end{conjecture}



Stanley's original conjecture \cite[Conjecture~4(a)]{S89} asked whether the \(h\)-vector of a standard graded Cohen--Macaulay domain is log-concave, possibly under the additional assumption that the domain is Gorenstein.


Musta\c{t}\u{a} and Payne \cite[Example~1.1]{MP05} 
constructed Gorenstein Ehrhart (normal affine semigroup) rings with nonunimodal $h$-vectors, which disprove \cite[Conjecture, p.~111]{H92}.  However, their example is not standard graded.  See also \cite[Theorem~4.2]{CSV25}.

The conjecture holds 
for standard graded Gorenstein Ehrhart rings. 
Indeed, by Bruns and R\"omer \cite[Corollary~7]{BR07}, it suffices to prove unimodality for reflexive polytopes with the integer decomposition property. Adiprasito, Papadakis, Petrotou and Steinmeyer \cite[Theorem~1.3]{APPS22} announced this result in 2022, and Adiprasito, Papadakis and Petrotou \cite[Theorem~1.4]{APP25} proved it. We recently extended unimodality to standard graded nearly Gorenstein Ehrhart rings \cite[Corollary~1.2]{HM26}.  On the other hand, Ferroni \cite[Theorems~1.2 and~1.4]{F26} showed that unimodality can fail for standard graded Ehrhart rings and that log-concavity can fail even in the Gorenstein case.

We show that unimodality can fail even for normal domains and for affine semigroup rings in dimension two.
Our first counterexample is a normal domain, whereas the second is an affine semigroup ring.

\begin{theorem}\label{normal}
There exists a two-dimensional standard graded normal Gorenstein domain over $\QQ$ with an isolated singularity and $h$-vector $(1,453,1768,1975,1974,1975,1768,453,1)$.
\end{theorem}

\begin{theorem}\label{curve}
There exists a projective monomial curve over $\QQ$ whose homogeneous coordinate ring is a standard graded Gorenstein domain with $h$-vector $(1,33,147,146,147,33,1)$.
\end{theorem}

Projective monomial curves also arise in counterexamples to the conjecture on flawless $h$-vectors \cite[Conjecture 1.4]{H89}.  See \cite{NR93, R95}.

\section{Proofs of Theorems~\ref{normal} and~\ref{curve}}

In this section, we give two counterexamples to the Stanley--Hibi conjecture. We carry out all computations over $\QQ$ with \Mtwo{}~1.24.11 \cite{M2}.

\begin{proof}[Proof of Theorem~\ref{normal}]
Let $S=\QQ[x_1,x_2,x_3,y,u,v]$ be the polynomial ring with $\deg y=7$ and all other variables of degree one. We consider the ideal $I=(f_1,f_2,f_3,f_4)$ of $S$, where
\[
 f_i=x_i^6-u^6+i v^6\quad(1\le i\le3),\qquad f_4=y^6-u^{42}-v^{42}.
\]
Set $A=S/I$ and $R=A^{(8)}=\bigoplus_{n\ge0}A_{8n}$. Let $J$ be the ideal of $4\times4$ minors of the Jacobian matrix of $f_1,\ldots,f_4$. We compute the dimensions of $A$ and $S/(I+J)$ in \Mtwo{}.
\begin{samepage}\begin{macaulay}
\begin{verbatim}
S = QQ[x_1..x_3, y, u, v, Degrees => {1,1,1,7,1,1}];
f = apply(1..3, i -> x_i^6 - u^6 + i*v^6);
I = ideal(f) + ideal(y^6 - u^42 - v^42);
J = minors(4, jacobian I);
print (dim(S/I), dim(S/(I+J)))
\end{verbatim}
\end{macaulay}\end{samepage}

We obtain $\dim A=2$ and $\dim S/(I+J)=0$. Thus $I$ has height four and $A$ is a complete intersection. By the Jacobian criterion $A$ is regular in codimension one, so it is normal by Serre's criterion. Since $A_0=\QQ$, there are no nontrivial idempotents in $A$. Hence $A$ is a domain. Its eighth Veronese subring $R$ is therefore a normal domain of dimension two and hence Cohen--Macaulay.

As $A$ is not standard graded, we must check that $A_8$ generates $R$ over $\QQ$. Set $C=A/(u^8,v^8)A$ and $D=C/(C_8)$. Since $u^8,v^8\in A_8$, we have $D\cong A/(A_8)$. Taking eighth Veronese subrings gives
\[
 C^{(8)}\cong R/(u^8,v^8)R,\qquad D^{(8)}\cong R/(R_1).
\]
Thus $R$ is standard graded if and only if $D_{8i}=0$ for all $i\ge1$. We use \Mtwo{} to check that $C$ is Artinian and to find the largest $m$ with $C_m\ne0$. As $D$ is a quotient of $C$, it suffices to compute both Hilbert functions in degrees $8i\le m$.
\begin{samepage}\begin{macaulay}
\begin{verbatim}
C = S/(I + ideal(u^8,v^8));
D = C/ideal basis(8,C);
m = first degree numerator reduceHilbert hilbertSeries C;
print (dim C, m)
print apply(0..(m//8), i -> hilbertFunction(8*i,D))
print apply(0..(m//8), i -> hilbertFunction(8*i,C))
\end{verbatim}
\end{macaulay}\end{samepage}

We obtain $\dim C=0$, $m=64$ and $D_{8i}=0$ for $1\le i\le8$. Thus $R$ is standard graded. Since $C^{(8)}$ is Artinian, $u^8,v^8$ form a linear system of parameters of $R$. As $R$ is Cohen--Macaulay, we have $h_i=\dim_{\QQ}C_{8i}$ for $0\le i\le8$. Thus
\[
 F(R,t)=\frac{1+453t+1768t^2+1975t^3+1974t^4+1975t^5+1768t^6+453t^7+t^8}{(1-t)^2}.
\]
By symmetry $R$ is Gorenstein \cite[Theorem~4.4]{S78}. Since $h_3=h_5=1975>1974=h_4$, its $h$-vector is not unimodal.

Finally, $R$ is singular at its homogeneous maximal ideal $\mathfrak m$ since $\dim_{\QQ}R_1=h_1+2=455>2$. As $R$ is regular in codimension one, its Jacobian ideal has height two. Being homogeneous, it has radical $\mathfrak m$. Hence the singularity is isolated.
\end{proof}

\begin{proof}[Proof of Theorem~\ref{curve}]
Let
\[
 \begin{aligned}
 E=\{&0,1,2,4,6,8,10,12,13,14,16,23,25,26,28,36,38,40,43,\\
     &46,49,52,53,55,56,58,59,61,62,65,111,114,124,126,508\}.
 \end{aligned}
\]
We consider the projective monomial curve in $\mathbb P^{34}_{\QQ}$ with homogeneous coordinate ring
\[
 R=\QQ[u^{508-a}v^a\mid a\in E]\subset\QQ[u,v],\qquad \deg(u^{508-a}v^a)=1.
\]
Each monomial generator has its $508$th power in $\QQ[u^{508},v^{508}]$. Hence $u^{508},v^{508}$ form a system of parameters. Set $B=R/(u^{508},v^{508})R$. Since $R$ is a domain, $F(R/u^{508}R,t)=(1-t)F(R,t)$. Comparing coefficients, we see that multiplication by $v^{508}$ on $R/u^{508}R$ is injective in every degree if and only if $F(B,t)=(1-t)^2F(R,t)$. We compute both Hilbert series in \Mtwo{}.\par\goodbreak

\begin{samepage}\begin{macaulay}
\begin{verbatim}
E = {0,1,2,4,6,8,10,12,13,14,16,23,25,26,28,36,38,40,
     43,46,49,52,53,55,56,58,59,61,62,65,111,114,124,126,508};
T = QQ[x, z_1..z_33, y];
U = QQ[u,v];
phi = map(U, T, apply(E, a -> u^(508-a)*v^a));
R = T/ker phi;
B = R/(x,y);
print reduceHilbert hilbertSeries R
print reduceHilbert hilbertSeries B
\end{verbatim}
\end{macaulay}\end{samepage}

We obtain
\[
 F(R,t)=\frac{F(B,t)}{(1-t)^2}=\frac{1+33t+147t^2+146t^3+147t^4+33t^5+t^6}{(1-t)^2}.
\]
Thus $u^{508},v^{508}$ form a regular sequence. Hence $R$ is Cohen--Macaulay and, by symmetry, Gorenstein \cite[Theorem~4.4]{S78}. Since $h_2=h_4=147>146=h_3$, its $h$-vector is not unimodal.
\end{proof}

\begin{remark}
Let $R$ be a standard graded Gorenstein domain with $d\ge2$ and $\operatorname{char} K=0$. Stanley \cite[Proposition~3.4]{S91} proved that $h_1\le h_i$ for $1\le i<s$. By symmetry, $h(R)$ is unimodal for $s\le5$. The example in Theorem~\ref{curve} has $s=6$, so this bound is sharp.
\end{remark}

Although the unimodality conjecture has been disproved, the problem of finding a complete combinatorial characterization of the $h$-vectors of standard graded Gorenstein domains remains open.

\subsection*{Acknowledgments}
Takayuki~Hibi was partially supported by JSPS KAKENHI JP25K07100. Sora~Miyashita was partially supported by JSPS KAKENHI JP25KJ1744.

\subsection*{AI declaration}
We sought counterexamples among normal domains and affine semigroup rings and chose to verify them by short \Mtwo{} computations. For the monomial curve, we proposed comparing the Hilbert series of $R$ and $B$ to prove that $u^{508},v^{508}$ form a regular sequence. ChatGPT (GPT-6.3 Astra, OpenAI) found the equations defining $A$ and the exponents in $E$. It helped develop both proofs, wrote and ran the code, and assisted with the literature search, references, drafting and revision. We take full responsibility for the manuscript.

\end{document}